\documentclass[10pt,a4paper]{article}
\usepackage[margin=23mm]{geometry}
\usepackage{amsmath,amssymb,amsthm,mathtools,graphicx,microtype,float}
\usepackage[T1]{fontenc}
\usepackage{lmodern}
\usepackage[hidelinks]{hyperref}
\newtheorem{theorem}{Theorem}
\newtheorem{proposition}[theorem]{Proposition}
\theoremstyle{remark}
\newtheorem*{remark}{Remark}
\newcommand{\Hh}{\mathcal H}
\newcommand{\K}{\mathcal K}
\newcommand{\C}{\mathbb C}
\newcommand{\R}{\mathbb R}
\newcommand{\norm}[1]{\left\lVert#1\right\rVert}
\DeclareMathOperator{\dist}{dist}
\DeclareMathOperator{\rank}{rank}
\title{From invariant subspaces to universal approximation in optimization}
\author{Krzysztof Le\'sniewski}
\date{3 December 2026}
\begin{document}\raggedbottom
\maketitle
\begin{abstract}
We relate the absence of nontrivial closed invariant subspaces to the approximation of optimal values. For a bounded operator with this property, the Krylov spaces generated by any nonzero vector approximate the infimum of every continuous, bounded-below objective. We also give conditions for norm convergence of approximate minimizers and illustrate the approach by an image inpainting experiment using a finite block from the recent construction of Claude (Anthropic).
\end{abstract}

\section{Introduction}
This short note presents a theoretical observation and a first numerical experiment. The research is still at an early stage, and further theoretical and computational investigations are underway. A recent preprint by Claude (Anthropic) \cite{Claude} reports a negative solution to the invariant subspace problem on a separable complex Hilbert space. We study its implications for optimization.

Krylov spaces are widely used in inverse problems \cite{Hansen,GazzolaSurvey,Caruso,GrimmLiang}. For example, given a bounded linear measurement operator $A\colon\Hh\to\mathcal Y$ between Hilbert spaces and data $b^\delta$, one may minimize
\begin{equation}\label{eq:objective}
 F(u)=\tfrac12\norm{Au-b^\delta}^2+\alpha\mathcal R(u),
 \qquad \alpha>0,
\end{equation}
where $\mathcal R$ is a regularizer. We ask whether one can generate search spaces independently of $A$ and $F$.

\section{A connection with optimization}
Let $\Hh$ be a separable infinite-dimensional complex Hilbert space. For $T\in\mathcal L(\Hh)$ and $x\in\Hh$, define the Krylov space
\[
 \K_m(T,x)=\operatorname{span}_{\C}\{x,Tx,\ldots,T^mx\}.
\]
A vector $x$ is cyclic for $T$ if the union of these spaces is dense in $\Hh$.
\begin{theorem}[Claude \cite{Claude}]\label{thm:claude}
There exists a bounded linear operator $T$ on $\Hh$, with $\norm T\leq1$, whose only closed invariant subspaces are $\{0\}$ and $\Hh$.
\end{theorem}
The result on $\ell^2(\mathbb N,\C)$ extends to $\Hh$ by unitary equivalence.

Consider now an arbitrary continuous function $F\colon\Hh\to\R$ bounded below. Instead of searching over $\Hh$, take an initial vector $x\neq0$ and search for elements of the form
\begin{equation}\label{eq:parameterization}
 u=p_c(T)x=\sum_{k=0}^m c_kT^kx,
 \qquad c=(c_0,\ldots,c_m)\in\C^{m+1}.
\end{equation}
This yields the finite-dimensional optimization problem
\begin{equation}
 \boxed{\quad \inf_{c\in\C^{m+1}} F\!\left(\sum_{k=0}^m c_kT^kx\right).\quad}
\end{equation}
The coefficients $c_k$ are the decision variables. The operator $T$ and the initial vector $x$ are fixed. The objective $F$ need not be convex.

\begin{proposition}[Approximation of optimal values]\label{prop:values}
Let $T$ be a bounded operator whose only closed invariant subspaces are $\{0\}$ and $\Hh$. For every $x\neq0$ and every continuous, bounded-below $F\colon\Hh\to\R$,
\begin{equation}\label{eq:values}
 \lim_{m\to\infty}\inf_{u\in\K_m(T,x)} F(u)=\inf_{u\in\Hh}F(u).
\end{equation}
If $F$ has a minimizer $u_*$ and there exist $\kappa,q>0$ such that $F(u)-F(u_*)\geq\kappa\norm{u-u_*}^q$ for all $u\in\Hh$, then every sequence $u_m\in\K_m(T,x)$ with $F(u_m)-\inf_{u\in\K_m(T,x)}F(u)\to0$ converges in norm to $u_*$.
\end{proposition}
\begin{proof}
Fix $x\neq 0$ and set
\[
 M_x=\overline{\bigcup_{m\geq0}\K_m(T,x)}.
\]
Since $\K_m(T,x)\subseteq\K_{m+1}(T,x)$, $M_x$ is a closed linear subspace. By boundedness of $T$,
\[
 T M_x\subseteq\overline{\bigcup_{m\geq0}T\K_m(T,x)}
 \subseteq\overline{\bigcup_{m\geq0}\K_{m+1}(T,x)}=M_x.
\]
Since $x\in M_x\setminus\{0\}$, the assumption on $T$ gives $M_x=\Hh$.

Let
\[
 v_*:=\inf_{u\in\Hh}F(u),\qquad
 v_m:=\inf_{u\in\K_m(T,x)}F(u).
\]
Then $v_*\leq v_{m+1}\leq v_m\leq F(0)$, so $v_m\to v_\infty\geq v_*$. For arbitrary $z\in\Hh$, let $P_m$ denote the orthogonal projection onto $\K_m(T,x)$. Since $M_x=\Hh$ and the spaces are nested,
\[
 \norm{P_mz-z}=\dist(z,\K_m(T,x))\longrightarrow0.
\]
By continuity of $F$,
\[
 v_m\leq F(P_mz)\longrightarrow F(z),
 \qquad v_\infty\leq F(z).
\]
Taking the infimum over $z\in\Hh$ yields
\[
 v_*\leq v_\infty\leq\inf_{z\in\Hh}F(z)=v_*,
\]
which proves \eqref{eq:values}.

Let $u_*$ be a minimizer satisfying
\[
 \forall u\in\Hh\qquad F(u)-F(u_*)\geq\kappa\norm{u-u_*}^q.
\]
For $u_m\in\K_m(T,x)$ with $F(u_m)-v_m\to0$, we have
\begin{align*}
 0\leq\kappa\norm{u_m-u_*}^q
 &\leq F(u_m)-F(u_*)\\
 &=\bigl(F(u_m)-v_m\bigr)+\bigl(v_m-v_*\bigr)
 \longrightarrow0,
\end{align*}
where $F(u_*)=v_*$ and $v_m\to v_*$ by \eqref{eq:values}. Since $\kappa,q>0$, it follows that $\norm{u_m-u_*}\to0$.
\end{proof}
\begin{remark}[Strong minimum]
The growth condition in Proposition~\ref{prop:values} can be replaced, for the norm convergence conclusion, by the weaker condition
\[
 \forall\epsilon>0\qquad
 \gamma(\epsilon):=\inf_{\norm{u-u_*}\geq\epsilon}
 \bigl(F(u)-F(u_*)\bigr)>0.
\]
Indeed, $F(u_m)-F(u_*)\to0$ by \eqref{eq:values} and the approximate optimality assumption. For any $\epsilon>0$,
\[
 \norm{u_m-u_*}\geq\epsilon
 \quad\Longrightarrow\quad F(u_m)-F(u_*)\geq\gamma(\epsilon)>0.
\]
Thus eventually $\norm{u_m-u_*}<\epsilon$, proving $u_m\to u_*$ in norm. The growth condition implies this condition with $\gamma(\epsilon)\geq\kappa\epsilon^q$ and provides a quantitative error estimate. In particular, if $F$ is $\mu$-strongly convex, the growth condition holds with $q=2$ and $\kappa=\mu/2$.
\end{remark}
Conversely, suppose that a bounded operator $T$ satisfies \eqref{eq:values} for every nonzero $x$ and every continuous, bounded-below objective $F$. Taking $F(u)=\norm{u-y}^2$ for arbitrary $y\in\Hh$ gives $\dist(y,\K_m(T,x))\to0$, so every nonzero $x$ is cyclic. Any nonzero closed invariant subspace contains the entire polynomial orbit of each of its elements and must therefore coincide with $\Hh$. Thus the absence of nontrivial closed invariant subspaces is equivalent to the universal approximation property \eqref{eq:values}. The same operator can therefore be used with different continuous objectives.

For the finite blocks of the construction in \cite{Claude}, write $T_N$ for the nilpotent blocks, $K_N$ for their nested finite-dimensional spaces, $P_N$ for the orthogonal projection onto $K_N$, and $\widehat T_N$ for the norm-preserving extensions described in \cite{Claude}. Then $P_Nx\to x$ and $\norm{T-\widehat T_N}\to0$. For a fixed polynomial $p$, $p(T_N)P_Nx=p(\widehat T_N)P_Nx\to p(T)x$, since polynomial evaluation is continuous in the operator norm.
\begin{proposition}[Finite-stage optimization]\label{prop:tower}
For the original block construction of Theorem~\ref{thm:claude}, every sequence of degrees $m_N\to\infty$ satisfies
\[
 \lim_{N\to\infty}\inf_{\deg p\leq m_N}F(p(T_N)P_Nx)=\inf_{u\in\Hh}F(u)
\]
under the assumptions of Proposition~\ref{prop:values}.
\end{proposition}
\begin{proof}
Given $\epsilon>0$, choose a fixed polynomial $p$ with $F(p(T)x)<\inf F+\epsilon$ by Proposition~\ref{prop:values}. It is admissible for sufficiently large $N$, and continuity gives $F(p(T_N)P_Nx)\to F(p(T)x)$. The reverse inequality follows because all candidates belong to $\Hh$.
\end{proof}
The approximation cannot be uniform over the unit sphere: for every finite $m$, a unit vector orthogonal to $\K_m(T,x)$ has distance one from that space.

\section{Image reconstruction}
We use a single finite block $S\in\C^{2304\times2304}$ obtained from the construction in \cite[Lemma 3.2]{Claude}. Starting from $t=J_3/4$, where $J_3$ is the three-dimensional forward shift, we take $768$ copies, $\tau=1/2$ and $\varepsilon=0.0232276$. The sparse construction, including the multipliers and the choice of basis, is given in the accompanying Python code. The resulting block has 6160 nonzero entries and satisfies the perturbation bound in the lemma. It is nilpotent and has a cyclic vector $e$ (the first coordinate vector), as well as proper invariant subspaces. Proposition~\ref{prop:tower} concerns the full infinite construction; here we use one finite block with different parameters for illustration.

\subsection{The optimization problem}
Let $n=2304$ and let $y\in\R^n$ be an image, with intensities scaled to $[0,1]$. The set $\Omega$ contains the observed pixel indices. Let $P_\Omega$ extract these pixels, so the noiseless data are $b=P_\Omega y$. Let $L$ be the discrete gradient (horizontal and vertical forward differences with no differences across the image boundary). We use quadratic gradient regularization:
\begin{equation}\label{eq:inpaint}
 \min_{u\in\R^n}\ \tfrac12\norm{P_\Omega u-b}_2^2+\tfrac\alpha2\norm{Lu}_2^2.
\end{equation}
To apply \eqref{eq:parameterization}, let $U$ be the real orthogonal map from frequency-ordered discrete cosine transform (DCT) coordinates to pixel coordinates. We represent the real image by $u=\operatorname{Re}(Up(S)x)$. Thus the real search space is
\[
 V_m=\{\operatorname{Re}(Uv):v\in\K_m(S,x)\}\subseteq\R^n.
\]
This identification is fixed independently of the missing pixel data. The real and imaginary parts of the complex Krylov basis, mapped by $U$, span $V_m$ over the reals. Let $B_m$ be any orthonormal real basis matrix of that space. The finite problem we solve is then
\begin{equation}
 \boxed{\quad \min_{c\in\R^{\rank B_m}}\ \tfrac12\norm{P_\Omega B_mc-b}_2^2
       +\tfrac\alpha2\norm{LB_mc}_2^2,\qquad u_m=B_mc.\quad}
\end{equation}
We compute $B_m$ using reorthogonalized Arnoldi vectors and rank-revealing real QR factorization. The objective in \eqref{eq:inpaint} is strictly convex: a vector in the kernel of both $P_\Omega$ and $L$ must be constant and vanish at an observed pixel, hence is zero. When $V_m=\R^n$, the reduced problem has the same unique solution as \eqref{eq:inpaint}.

\subsection{Numerical experiment}
We use the $48\times48$ grayscale Cameraman image (the CC0 photograph by Lav Varshney distributed in scikit-image \cite{Camera}, resized with antialiasing). For each observation fraction $30\%$, $50\%$, $70\%$ and $90\%$, ten random masks are sampled. The masks are paired across fractions and seeds. We fix $\alpha=10^{-3}$, use the same $2304$-dimensional matrix $S$, and compare the canonical seed $e$ and a fixed complex Gaussian seed. The seed and masks are generated independently of the unobserved values. Intensities are clipped to $[0,1]$ after solving the reduced quadratic problem.

\begin{figure}[H]
 \centering\includegraphics[width=\linewidth]{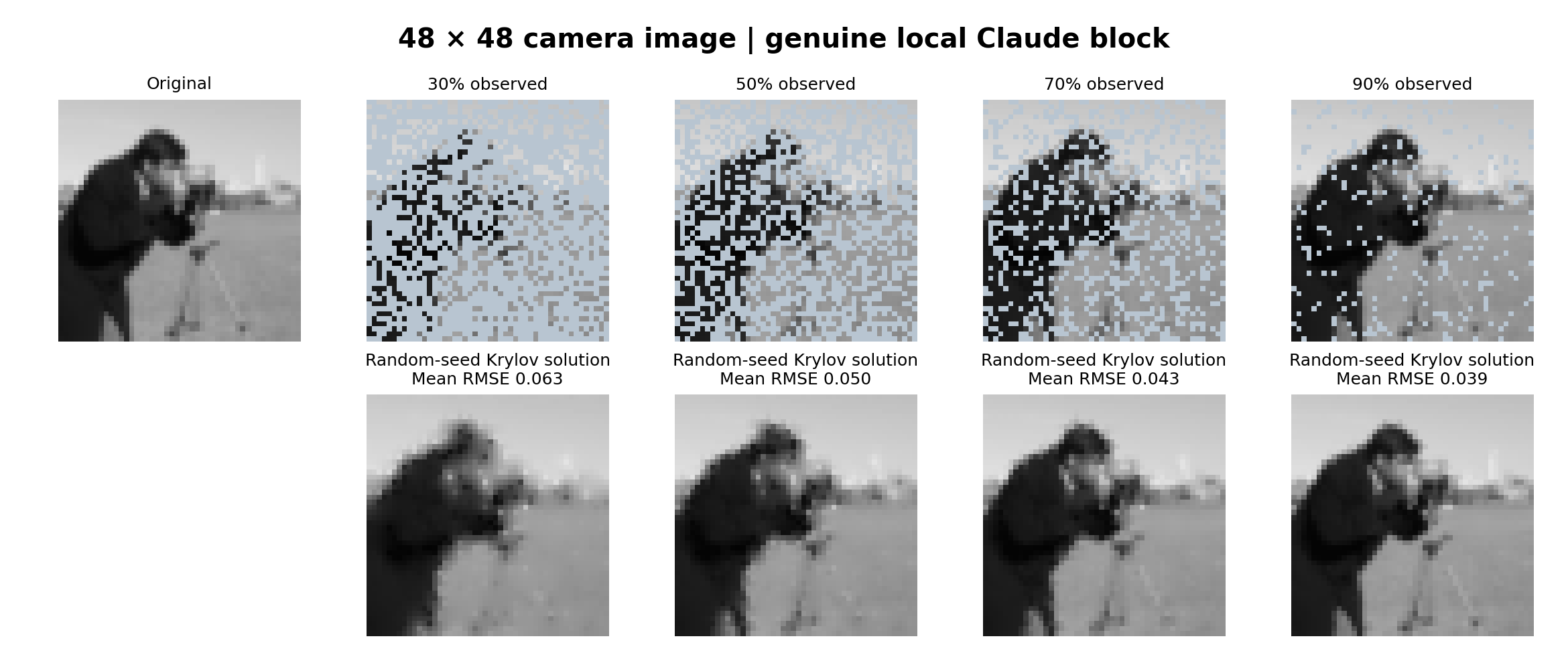}
 \caption{Cameraman ($48\times48$): original image, one representative mask for each observation fraction (blue-gray denotes missing pixels), and reconstructions from the same complex Gaussian initial vector. The displayed RMSE values are means over ten masks.}\label{fig:images}
\end{figure}

\begin{figure}[H]
 \centering\includegraphics[width=\linewidth]{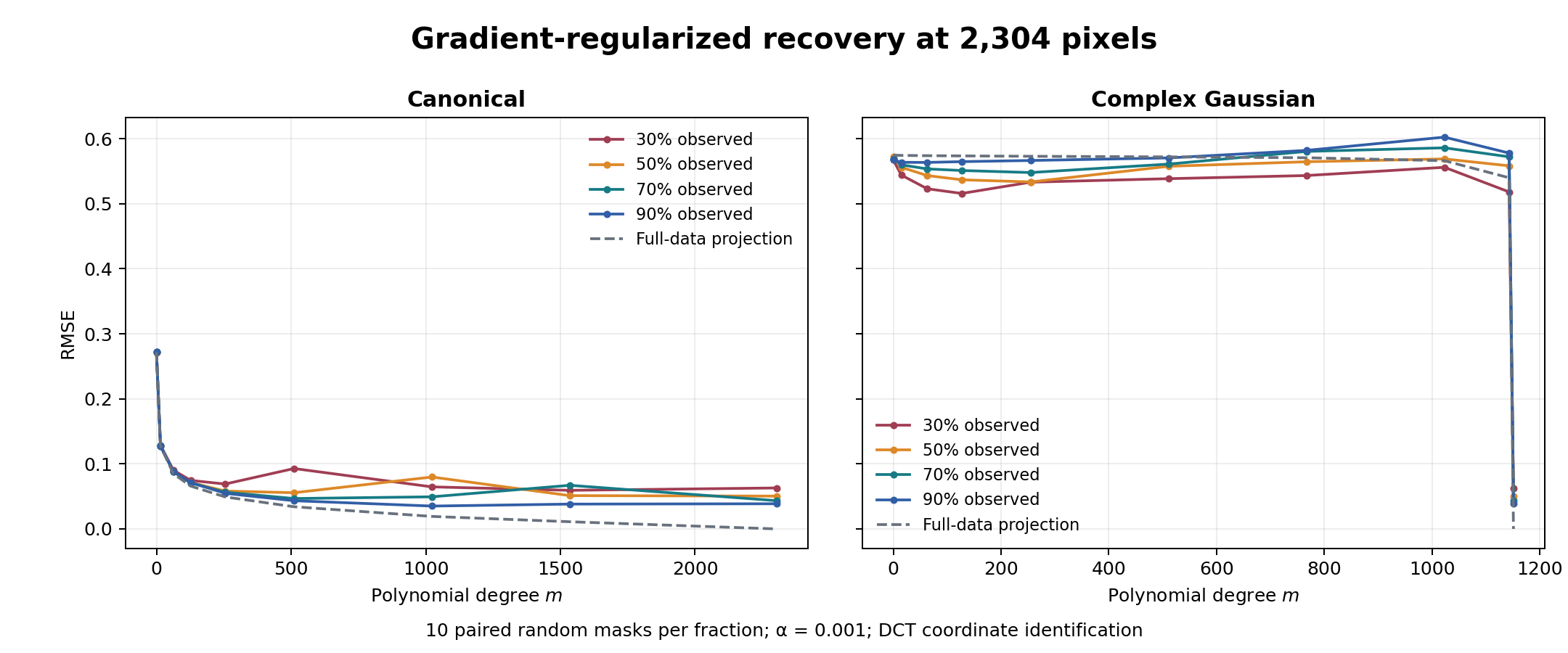}
 \caption{Mean missing-pixel RMSE versus polynomial degree for a canonical seed and a complex Gaussian seed. The dashed curve is the full-data projection error over all pixels. The two panels have different degree ranges.}\label{fig:curves}
\end{figure}

The polynomial degree $m$ varies while the regularizer and the operator remain fixed. We report the root mean squared error (RMSE) on the missing pixels, averaged over the ten masks. Figure~\ref{fig:images} illustrates the reconstructions obtained for the complex Gaussian seed when the real search space reaches full dimension. Figure~\ref{fig:curves} shows the errors as the degree increases, together with the full-data projection error, which measures representation independently of the incomplete-data recovery problem.


For the canonical seed the ordered cyclic basis of the block has triangular columns with nonzero diagonal. Consequently, $\K_m(S,e)$ equals the span of the first $m+1$ coordinate vectors, and the DCT identification yields a standard low-frequency representation. This explains the relatively small errors for low degrees in the left panel. The Gaussian seed generates a different family of spaces. Its projection error remains large until the real search space approaches full dimension. At $m=1151$, the numerical rank is $2304$, since realification can contribute two real directions per complex Krylov vector. At this degree the reconstruction error matches that of the full-space solution.

For all forty masks, the full-rank and direct pixel-coordinate reconstructions agreed after clipping to within $10^{-8}$ in maximum absolute pixel difference. The low-degree results depend strongly on the initial vector and the choice of coordinates.

\section{Conclusion}
The absence of nontrivial closed invariant subspaces is equivalent to the universal approximation property for continuous, bounded-below objectives. A remaining question is how to choose initial vectors and coordinates so that low-dimensional Krylov spaces yield useful approximations. The numerical experiment illustrates this dependence and motivates further study.

\paragraph{AI assistance.} ChatGPT was used for assistance in drafting the manuscript and implementing the numerical experiments.

\end{document}